\documentclass[11pt]{article}

\usepackage[margin=1in]{geometry}
\usepackage{amsmath,amssymb,amsthm,mathtools}
\usepackage{enumitem}
\usepackage{microtype}
\usepackage{footmisc}
\DefineFNsymbols{titlemarks}[math]{\ast\star}
\usepackage[pdfusetitle,colorlinks=true,linkcolor=blue,citecolor=blue,urlcolor=blue]{hyperref}
\numberwithin{equation}{section}

\newtheorem{theorem}{Theorem}[section]
\newtheorem{proposition}[theorem]{Proposition}
\newtheorem{lemma}[theorem]{Lemma}
\newtheorem{corollary}[theorem]{Corollary}

\newcommand{\D}{\mathbb D}
\newcommand{\B}{\mathbb{B}}
\newcommand{\s}{\mathbb{S}}
\newcommand{\C}{\mathbb C}
\newcommand{\hol}{\mathcal{H}}
\newcommand{\HT}{\mathcal{HT}}
\newcommand{\CT}{\mathcal{CT}}
\newcommand{\BT}{\mathcal{BT}}
\DeclareMathOperator*{\esssup}{ess\,sup}

\title{Weak factorization and Hankel forms for holomorphic Hardy type tent spaces}
\makeatletter
\g@addto@macro\@thanks{%
  \protect\footnotetext[2]{The first author is supported by National Natural Science Foundation
    of China (No.~12501170) and Young Talent Fund of Association for Science
    and Technology in Shaanxi, China (No.~20260506). The second author is
    supported by National Natural Science Foundation of China (No.~12401091).}}
\makeatother
\author{%
  Jiale Chen\textsuperscript{a},\enspace Bin Liu\textsuperscript{b,c,}%
  \thanks{Corresponding author.\newline
    \emph{Email addresses:}
    \href{mailto:jialechen@snnu.edu.cn}{\nolinkurl{jialechen@snnu.edu.cn}} (Jiale Chen),
    \href{mailto:liubin_taixi@163.com}{\nolinkurl{liubin_taixi@163.com}} (Bin Liu).}\\[0.65em]
  \parbox{0.97\textwidth}{\centering\small\itshape
    \textsuperscript{a}\,School of Mathematics and Statistics, Shaanxi Normal University,
    \mbox{Xi'an, 710119, China}\\[0.2em]
    \textsuperscript{b}\,Department of Mathematics, Shantou University,
    \mbox{Shantou, Guangdong, 515063, P.R.~China}\\[0.2em]
    \textsuperscript{c}\,School of Mathematical Sciences, Chengdu University of Technology,
    \mbox{Chengdu, Sichuan, 610059, China}}%
}
\date{}
\hypersetup{pdfauthor={Jiale Chen, Bin Liu}}

\begin{document}
\begingroup
  \setfnsymbol{titlemarks}
  \hypersetup{urlcolor=black}
  \maketitle
\endgroup
\allowdisplaybreaks[4]

\begin{abstract}
We establish weak factorizations for holomorphic Hardy type tent spaces $\HT_{q,\alpha}^p$ on the unit ball for $1\leq p,q<\infty$ and $\alpha>-n-1$. The proof uses an atomic decomposition valid for all $0<p,q<\infty$, together with factorization of sequence tent spaces and finite sign averaging. As an application, we characterize bounded Hankel forms and the associated small Hankel operators, including the cases $p=1$ and $q=1$.
\end{abstract}



\section{Introduction}
\label{sec:introduction}

Let $\B_n$ be the open unit ball of $\mathbb{C}^n$ and $\s_n=\partial\B_n$ be the unit sphere. For $\xi\in\s_n$ and $\gamma>2$, let $\Gamma_{\gamma}(\xi)$ denote the Kor\'{a}nyi region defined by
$$\Gamma_{\gamma}(\xi)=\left\{z\in\B_n:|1-\langle z,\xi\rangle|<\frac{\gamma}{2}\left(1-|z|^2\right)\right\}.$$
Throughout the paper, we fix $\Gamma(\xi)=\Gamma_3(\xi)$. In particular, $0\in\Gamma(\xi)$ for every $\xi\in\s_n$. Given $0<p,q<\infty$ and $\alpha>-n-1$, the tent space $T^p_{q,\alpha}$ consists of measurable functions $f$ on $\B_n$ such that
$$\|f\|_{T_{q,\alpha}^p}=\left(\int_{\s_n}\left(\int_{\Gamma(\xi)}|f(z)|^q(1-|z|^2)^{\alpha}dV(z)\right)^{p/q}d\sigma(\xi)\right)^{1/p}
<\infty,$$
where $dV$ is the normalized Lebesgue measure on $\B_n$ and $d\sigma$ is the normalized area measure on $\s_n$. The region $\Gamma(\xi)$ can be replaced by $\Gamma_{\gamma}(\xi)$ for any fixed $\gamma>2$, with an equivalent (quasi-)norm. The holomorphic Hardy type tent space $\HT_{q,\alpha}^p$ is defined by
$$\HT_{q,\alpha}^p=T_{q,\alpha}^p\cap\hol(\B_n)$$
with the inherited (quasi-)norm, where $\hol(\B_n)$ is the set of holomorphic functions on $\B_n$.

Tent spaces were introduced by Coifman, Meyer and Stein \cite{CoifmanMeyerStein} and have been used extensively in harmonic analysis and operator theory; see \cite{CohnVerbitsky,Luecking91,LvPau,LvPau-2,LvPauWang,MPPW,Pau,PauPerala,PelaezRattya,PRS}. Per\"al\"a \cite{Perala} studied their holomorphic versions on the unit ball. For related works on Carleson measures, embeddings and integration operators, see \cite{AguilarGalanopoulos,AguilarMasPelaezRattya,ChNi,Chen,WangZhou}. For $0<p<\infty$ and $\alpha>-n-1$, the space $\HT_{p,\alpha}^p$ coincides, with equivalent quasi-norms, with the weighted Bergman space $A_{n+\alpha}^p$, consisting of holomorphic functions $f$ on $\B_n$ such that
$$\|f\|_{A^p_{n+\alpha}}=\left(\int_{\B_n}|f(z)|^p(1-|z|^2)^{n+\alpha}dV(z)\right)^{1/p}<\infty.$$

The classical Riesz theorem \cite[Theorem 2.3, p. 53]{Ga} implies that every function $f$ in the Hardy space $H^p(\D)$ over the unit disk $\D$ admits a strong factorization $f=gh$, where $g\in H^{p_1}(\D)$, $h\in H^{p_2}(\D)$ and $\|g\|_{H^{p_1}(\D)}\|h\|_{H^{p_2}(\D)}=\|f\|_{H^p(\D)}$, whenever $0<p_1,p_2<\infty$ and $1/p=1/p_1+1/p_2$. Horowitz \cite{Ho} established factorization theorems for Bergman spaces on $\D$; see also \cite{KR,PR} for corresponding results for more general weighted Bergman spaces. Such strong factorizations fail in general for Hardy and Bergman spaces on $\B_n$ when $n\geq2$ \cite{Go}, motivating the study of weak factorizations.

Let $X$ and $Y$ be Banach or quasi-Banach spaces of holomorphic functions on $\B_n$ whose point evaluations are bounded uniformly
on compact subsets. The weak product $X\odot Y$ consists of all functions $f$ admitting a representation
\[
f=\sum_{k=1}^{\infty}g_kh_k,
\qquad g_k\in X,\quad h_k\in Y,
\]
such that
\[
\sum_{k=1}^{\infty}\|g_k\|_X\|h_k\|_Y<\infty.
\]
Every such series converges uniformly on compact subsets of $\B_n$. We equip $X\odot Y$ with the norm
\[
\|f\|_{X\odot Y}=
\inf\left\{
\sum_{k=1}^{\infty}\|g_k\|_X\|h_k\|_Y:
f=\sum_{k=1}^{\infty}g_kh_k
\right\},
\]
where the infimum is taken over all such representations of $f$. With this norm, $X\odot Y$ is a Banach space, and finite sums
of products are dense in $X\odot Y$.

When $0<p\leq1$, weak factorizations for the Hardy spaces $H^p$ and the weighted Bergman spaces $A^p_{n+\alpha}$ on the unit ball $\B_n$ are consequences of the corresponding atomic decompositions; see \cite{CRW,GL} for Hardy spaces, and \cite{CR} or \cite[Corollary 2.33]{Zhu} for Bergman spaces. For the case $1<p<\infty$, Pau and Zhao \cite{PauZhao} established the following weak factorization for the weighted Bergman spaces $A^p_{n+\alpha}$:
$$A^p_{n+\alpha}=A^{p_1}_{n+\alpha_1}\odot A^{p_2}_{n+\alpha_2}$$
with equivalent norms for any $1<p_1,p_2<\infty$ and $\alpha,\alpha_1,\alpha_2>-n-1$ that satisfy
$$\frac{1}{p}=\frac{1}{p_1}+\frac{1}{p_2},\quad
\frac{\alpha}{p}=\frac{\alpha_1}{p_1}+\frac{\alpha_2}{p_2}.$$

The following theorem establishes a weak factorization for holomorphic tent spaces, allowing distinct inner and outer exponents and including
the endpoints $p=1$ and $q=1$. When $p=q>1$ and $p_j=q_j$ for $j=1,2$, the conclusion agrees with the weighted Bergman space factorization
in \cite[Theorem 1]{PauZhao}.

\begin{theorem}\label{thm:intro-canonical}
Let $1\leq p,q<\infty$ and $\alpha>-n-1$. Then
$$\HT_{q,\alpha}^p=\HT_{q_1,\alpha_1}^{p_1}\odot \HT_{q_2,\alpha_2}^{p_2}$$
with equivalent norms for any $1<p_1,p_2,q_1,q_2<\infty$ and $\alpha_1,\alpha_2>-n-1$ satisfying
\begin{equation}\label{eq:intro-balance}
\frac1p=\frac1{p_1}+\frac1{p_2},
\quad
\frac1q=\frac1{q_1}+\frac1{q_2},
\quad
\frac{\alpha}{q}=\frac{\alpha_1}{q_1}+\frac{\alpha_2}{q_2}.
\end{equation}
\end{theorem}

In \cite[Corollary 1.2]{Chen}, the inclusion between holomorphic Hardy type tent spaces is completely characterized, which yields the following rigidity principle on parameters: for any $0<p,q,s,t<\infty$ and $\alpha,\beta>-n-1$, if $\HT_{q,\alpha}^p=\HT_{s,\beta}^t$ with equivalent (quasi-)norms, then $p=t$, $q=s$ and $\alpha=\beta$. This fact together with Theorem \ref{thm:intro-canonical} gives the following parameter characterization when both sums of reciprocal factor exponents are at most one.

\begin{corollary}\label{cor:intro-complete}
Let $1\leq p,p_1,p_2,q,q_1,q_2<\infty$ and $\alpha,\alpha_1,\alpha_2>-n-1$. Assume that
\[
\frac1{p_1}+\frac1{p_2}\leq1,
\qquad
\frac1{q_1}+\frac1{q_2}\leq1.
\]
Then
$$\HT_{q,\alpha}^p=\HT_{q_1,\alpha_1}^{p_1}\odot\HT_{q_2,\alpha_2}^{p_2}$$
with equivalent norms if and only if \eqref{eq:intro-balance} holds.
\end{corollary}

It is well-known that bounded Hankel forms are closely related to weak products of holomorphic function spaces; see \cite{ARSW,CascanteFabrega,DRWW,PauZhao} and the references therein. For $\alpha>-n-1$, write
\[
\langle f,g\rangle_{n+\alpha}=\int_{\B_n}f(z)\overline{g(z)}(1-|z|^2)^{n+\alpha}\,dV(z)
\]
whenever the integral is absolutely convergent. Given $b\in A^1_{n+\alpha}$, the Hankel form $H_b$ with the symbol $b$ is defined for holomorphic polynomials $P,Q$ by
\begin{equation}\label{eq:hankel-form}
H_b(P,Q)=\langle PQ,b\rangle_{n+\alpha}.
\end{equation}
We say that $H_b$ is bounded on $\HT_{q_1,\alpha_1}^{p_1}\times\HT_{q_2,\alpha_2}^{p_2}$ if there exists $C>0$ such that
$$|H_b(P,Q)|\leq C\|P\|_{\HT_{q_1,\alpha_1}^{p_1}}\|Q\|_{\HT_{q_2,\alpha_2}^{p_2}}$$
for all polynomials $P,Q$. Polynomial density then gives a unique bounded bilinear extension to these spaces.
The norm $\|H_b\|$ is defined as the least of such constants $C$.

Applying Theorem~\ref{thm:intro-canonical} and Per\"al\"a's duality results \cite{Perala} gives the following characterization for the boundedness of $H_b$. The definitions of the Hardy--Carleson type tent spaces $\CT_{q,\alpha}$, the Hardy--Bloch type tent spaces $\BT^p$ and the Bloch space $\mathcal{B}$ are given in Section~\ref{sec:preliminaries}.

\begin{theorem}\label{thm:intro-hankel}
Let $1\leq p,q<\infty$, $1<p_1,p_2,q_1,q_2<\infty$ and $\alpha,\alpha_1,\alpha_2>-n-1$ satisfy \eqref{eq:intro-balance}. For $b\in A_{n+\alpha}^1$, the Hankel form $H_b$ is bounded on $\HT_{q_1,\alpha_1}^{p_1}\times\HT_{q_2,\alpha_2}^{p_2}$ if and only if
$$
b\in
\begin{cases}
\HT_{q',\alpha}^{p'},&1<p,q<\infty,\\
\CT_{q',\alpha},&p=1<q<\infty,\\
\BT^{p'},&q=1<p<\infty,\\
\mathcal B,&p=q=1.
\end{cases}
$$
In each case, $\|H_b\|$ is comparable to the norm of $b$ in the corresponding space.
\end{theorem}

We also consider the associated small Hankel operators, as in \cite{PauZhao}. For $\alpha>-n-1$, the weighted Bergman projection $P_{n+\alpha}$ is given by
\begin{equation}\label{eq:weighted-bergman-projection}
P_{n+\alpha}F(z)
=\frac{\Gamma(2n+1+\alpha)}{n!\,\Gamma(n+\alpha+1)}
\int_{\B_n}\frac{F(w)(1-|w|^2)^{n+\alpha}}
{(1-\langle z,w\rangle)^{2n+1+\alpha}}\,dV(w).
\end{equation}
For $b\in A_{n+\alpha}^1$, the small Hankel operator $h^{n+\alpha}_{\overline{b}}$ is defined for holomorphic polynomials by
\begin{equation}\label{eq:small-hankel-definition}
h_{\overline b}^{\,n+\alpha}f
=\overline{P_{n+\alpha}(b\overline f)}.
\end{equation}
This is a linear operator with anti-holomorphic values. For a holomorphic function space $X$, write $\overline X=\{\overline f:f\in X\}$, with $\|\overline f\|_{\overline X}=\|f\|_X$.

\begin{proposition}\label{prop:hankel-form-operator}
Let $1<p_1,p_2,q_1,q_2<\infty$ and $\alpha,\alpha_1,\alpha_2>-n-1$. Assume that
\begin{equation}\label{eq:hankel-range-weight}
\beta=q_2'\left(\alpha-\frac{\alpha_2}{q_2}\right)>-n-1.
\end{equation}
For $b\in A_{n+\alpha}^1$, the Hankel form $H_b$ is bounded on $\HT_{q_1,\alpha_1}^{p_1}\times\HT_{q_2,\alpha_2}^{p_2}$ if and only if $h_{\overline b}^{\,n+\alpha}$ extends to a bounded operator
\[
h_{\overline b}^{\,n+\alpha}:
\HT_{q_1,\alpha_1}^{p_1}\to
\overline{\HT_{q_2',\beta}^{p_2'}}.
\]
Moreover, $\|h_{\overline b}^{\,n+\alpha}\|\asymp\|H_b\|$.
When these conditions hold, for all $f\in\HT_{q_1,\alpha_1}^{p_1}$ and $g\in\HT_{q_2,\alpha_2}^{p_2}$,
\begin{equation}\label{eq:hankel-operator-pairing}
H_b(f,g)=\int_{\B_n}g(z)\bigl(h_{\overline b}^{\,n+\alpha}f\bigr)(z)
(1-|z|^2)^{n+\alpha}\,dV(z),
\end{equation}
and this integral is absolutely convergent.
\end{proposition}

Under the hypotheses of Theorem~\ref{thm:intro-hankel}, the condition $\beta>-n-1$ is automatic, since
\[
\frac{n+1+\beta}{q_2'}
=\frac{n+1+\alpha_1}{q_1}
 +\left(1-\frac1q\right)(n+1+\alpha)>0.
\]
Thus the four symbol conditions in that theorem also characterize boundedness of the small Hankel operators in Proposition~\ref{prop:hankel-form-operator}, with comparable norms. The indices $1$ and $2$ can be interchanged. When these boundedness conditions hold, formula~\eqref{eq:small-hankel-definition} is valid for every $f\in\HT_{q_1,\alpha_1}^{p_1}$, with $b\overline f\in L^1(dV_{n+\alpha})$.

At $q=1$, the identity $H_b(f,g)=\langle fg,b\rangle_{n+\alpha}$ uses the continuous pairing in \eqref{eq:dual-pairing-limit}. In this case, \eqref{eq:hankel-operator-pairing} expresses $H_b(f,g)$ as an absolutely convergent integral without requiring $fg\overline b\in L^1(dV_{n+\alpha})$.

If $\alpha=\alpha_2$, then $\beta=\alpha_2$. At $p=1$, we have $p_2'=p_1$; at $q=1$, we have $q_2'=q_1$ and $\beta=\alpha_1$. In particular, when $p=q=1$, the operator
\[
h_{\overline b}^{\,n+\alpha}:\HT_{q_1,\alpha_1}^{p_1}
\to \overline{\HT_{q_1,\alpha_1}^{p_1}}
\]
is bounded if and only if $b\in\mathcal B$, with comparable norms.

When $p_j=q_j$ for $j=1,2$, Proposition~\ref{prop:hankel-form-operator} becomes the corresponding statement for
\[
h_{\overline b}^{\,n+\alpha}:A_{n+\alpha_1}^{p_1}
\to \overline{A_{n+\beta}^{p_2'}},
\qquad
n+\alpha=\frac{n+\alpha_2}{p_2}+\frac{n+\beta}{p_2'},
\]
in agreement with the weighted Bergman duality relation in \cite{PauZhao}.

Pau and Zhao \cite{PauZhao} obtained weak factorization from boundedness of Hankel forms. Our proof starts with an atomic decomposition of $\HT^p_{q,\alpha}$ for all $0<p,q<\infty$ and $\alpha>-n-1$ (Theorem~\ref{atomic}). Factorization of the coefficient sequences and finite sign averaging then give the weak product representation. For $p,q\geq1$, the product estimate yields equality of the spaces. Duality gives the Hankel form characterization and its small Hankel operator formulation.

This paper is organized as follows. Section~\ref{sec:preliminaries} collects some preliminaries. Section~\ref{sec:atomic} establishes an atomic decomposition for $\HT_{q,\alpha}^p$, and Section~\ref{sec:proof} proves the main results.

Throughout the paper, the notation $A\lesssim B$ means that $A\leq CB$ for some inessential constant $C>0$. If $A\lesssim B\lesssim A$, then we write $A\asymp B$. For $1<p<\infty$, we use $p'$ to denote its conjugate exponent, i.e. $1/p+1/p'=1$.

\section{Preliminaries}
\label{sec:preliminaries}

For any real $\beta$, put
\[
dV_\beta(z)=(1-|z|^2)^\beta dV(z),
\qquad V_\beta(E)=\int_E dV_\beta(z).
\]
If $\beta>-1$, then the measure $V_{\beta}$ is finite on $\B_n$, and
\[
V_\beta(\B_n)=\frac{n!\,\Gamma(\beta+1)}{\Gamma(n+\beta+1)}.
\]

For a multi-index $\nu=(\nu_1,\ldots,\nu_n)\in\mathbb N_0^n$,
where $\mathbb N_0=\{0,1,2,\ldots\}$, write
\[
|\nu|=\nu_1+\cdots+\nu_n,\qquad
z^\nu=z_1^{\nu_1}\cdots z_n^{\nu_n},\qquad
\partial^\nu
=\frac{\partial^{|\nu|}}
{\partial z_1^{\nu_1}\cdots\partial z_n^{\nu_n}}.
\]
For $\beta>-1$ and $u\in A_\beta^1$, orthogonality of monomials gives
\begin{equation}\label{eq:monomial-pairing}
\int_{\B_n}z^\nu\overline{u(z)}\,dV_\beta(z)
=\frac{n!\,\Gamma(\beta+1)}
{\Gamma(n+\beta+1+|\nu|)}
\overline{\partial^\nu u(0)}.
\end{equation}
We will also use the following consequence of \cite[Lemma 7 and Corollary 8]{Perala}: for $0<p,q<\infty$ and $\alpha>-n-1$, polynomials are dense in $\HT_{q,\alpha}^p$, and, with $f_r(z)=f(rz)$,
\begin{equation}\label{eq:dilation-convergence}
\lim_{r\to1^-}\|f_r-f\|_{\HT_{q,\alpha}^p}=0,
\qquad
\sup_{0<r<1}\|f_r\|_{\HT_{q,\alpha}^p}
\lesssim\|f\|_{\HT_{q,\alpha}^p}.
\end{equation}

The pointwise estimate \cite[Lemma 2.2]{WangZhou} gives
\begin{equation}\label{eq:tent-pointwise}
|f(z)|\lesssim
\frac{\|f\|_{\HT_{q,\alpha}^p}}
{(1-|z|^2)^{(n+1+\alpha)/q+n/p}},
\qquad f\in\HT_{q,\alpha}^p,\quad z\in\B_n.
\end{equation}
Thus convergence in the tent quasi-norm implies uniform convergence on compact subsets.
Together with Fatou's lemma, this also proves completeness of $\HT_{q,\alpha}^p$.

\subsection{Bergman metric and admissible regions}

Let $\beta(\cdot,\cdot)$ be the Bergman metric on $\B_n$. Given $z\in\B_n$ and $r>0$, we use
$$D(z,r)=\{w\in\B_n:\beta(z,w)<r\}$$
to denote the Bergman metric ball centered at $z$ with radius $r$. We will need a well-known result on decomposition of the unit
ball $\B_n$. By \cite[Theorem 2.23]{Zhu}, there exists a positive integer $N$ such that for any $0<r<1$ we can find a sequence $\{a_k\}\subset\mathbb{B}_n$ with the following properties:
\begin{enumerate}
	\item [(i)] $\mathbb{B}_n=\bigcup_kD(a_k,r)$;
	\item [(ii)] The sets $D(a_k,r/4)$ are mutually disjoint;
	\item [(iii)] Each point $z\in\mathbb{B}_n$ belongs to at most $N$ of the sets $D(a_k,4r)$.
\end{enumerate}
Any sequence $\{a_k\}$ satisfying the above conditions is called an $r$-lattice (in the Bergman metric).

For every $r>0$ and $\gamma>2$, there exists $\gamma'>2$ such that
$$\bigcup_{z\in\Gamma_{\gamma}(\xi)}D(z,r)\subset\Gamma_{\gamma'}(\xi).$$
We will write $\widetilde{\Gamma}(\xi)$ to indicate this change of aperture.

For $z\in\B_n$, write $I(z)=\{\xi\in\s_n:z\in\Gamma(\xi)\}$. Then $\sigma(I(z))\asymp(1-|z|^2)^n$, and it follows from Fubini's theorem that
\begin{equation}\label{area_method}
\int_{\B_n}\varphi(z)d\mu(z)\asymp
\int_{\s_n}\int_{\Gamma(\xi)}\varphi(z)\frac{d\mu(z)}{(1-|z|^2)^n}d\sigma(\xi),
\end{equation}
where $\varphi$ is a positive measurable function and $\mu$ is a positive Borel measure on $\B_n$. An immediate consequence of \eqref{area_method} is that $\HT_{p,\alpha}^p=A_{n+\alpha}^p$ for all $0<p<\infty$ and $\alpha>-n-1$.

\subsection{Tent spaces of sequences}
We will need a discrete version of tent spaces. Given $0<p,q<\infty$ and an $r$-lattice $Z=\{a_k\}$, the sequence tent space $T_q^p(Z)$ consists of all sequences $c=\{c_k\}$ such that
\[
\|c\|_{T_q^p(Z)}=
\left(
\int_{\s_n}
\left(
\sum_{a_k\in\Gamma(\xi)}|c_k|^q
\right)^{p/q}d\sigma(\xi)
\right)^{1/p}<\infty.
\]
The following lemma is immediate from the dominated convergence theorem.

\begin{lemma}\label{lem:sequence-density}
Let $0<p,q<\infty$ and $Z=\{a_k\}$ be an $r$-lattice. For $c\in T_q^p(Z)$, put $c^{(N)}=(c_1,\ldots,c_N,0,\ldots)$. Then
\[
\lim_{N\to\infty}\|c-c^{(N)}\|_{T_q^p(Z)}=0.
\]
\end{lemma}

The following result concerns factorization of sequence tent spaces, which can be found in \cite[Proposition 6]{MPPW}.

\begin{proposition}\label{factor}
Let $Z=\{a_k\}$ be an $r$-lattice. Suppose that $0<p<p_1,p_2<\infty$, $0<q<q_1,q_2<\infty$ and
$$\frac{1}{p}=\frac{1}{p_1}+\frac{1}{p_2},\quad \frac{1}{q}=\frac{1}{q_1}+\frac{1}{q_2}.$$
Then
$$T_q^p(Z)=T^{p_1}_{q_1}(Z)\cdot T^{p_2}_{q_2}(Z).$$
In particular, for every $\lambda=\{\lambda_k\}\in T_q^p(Z)$, there exist sequences $c=\{c_k\}\in T_{q_1}^{p_1}(Z)$ and $d=\{d_k\}\in T^{p_2}_{q_2}(Z)$ such that $\lambda_k=c_kd_k$, and
$$\|c\|_{T^{p_1}_{q_1}(Z)}\cdot\|d\|_{T^{p_2}_{q_2}(Z)}\lesssim\|\lambda\|_{T_q^p(Z)}.$$
\end{proposition}

\subsection{Duality of holomorphic Hardy type tent spaces}

Let $0<p,q<\infty$ and $\alpha>-n-1$. The tent space $T_{\infty}^p$ consists of those measurable functions $f$ on $\B_n$ with
$$\|f\|_{T_{\infty}^p}=\left(\int_{\s_n}\esssup_{z\in\Gamma(\xi)}|f(z)|^pd\sigma(\xi)\right)^{1/p}<\infty.$$
In order to treat the endpoint $p=\infty$, we write $Q(0):=\B_n$ and
$$Q(u)=\{z\in\B_n:|1-\langle z,u/|u|\rangle|<1-|u|^2\}$$
for $u\in\B_n\setminus\{0\}$. The tent space $T_{q,\alpha}^{\infty}$ consists of measurable functions $f$ on $\B_n$ with
$$\|f\|_{T_{q,\alpha}^{\infty}}=
\esssup_{\xi\in\s_n}\left(\sup_{u\in\Gamma(\xi)}\frac{1}{(1-|u|^2)^n}
\int_{Q(u)}|f(z)|^q(1-|z|^2)^{n+\alpha}dV(z)\right)^{1/q}<\infty.$$

For $1\leq q<\infty$ and $\alpha>-n-1$, the Hardy--Carleson type tent space $\CT_{q,\alpha}$ is defined by
$$\CT_{q,\alpha}=T_{q,\alpha}^{\infty}\cap\hol(\B_n)$$
with the inherited norm. For $1<p<\infty$, the Hardy--Bloch type tent space $\BT^p$
consists of holomorphic functions $f$ on $\B_n$ such that
the function $z\mapsto(1-|z|^2)Rf(z)$ belongs to $T_\infty^p$, where $Rf$ is the radial derivative of $f$, given by
$$Rf(z)=\sum_{k=1}^{n}z_k\frac{\partial f}{\partial z_k}(z),\quad z=(z_1,\dots,z_n)\in\B_n.$$
Moreover, the expression
\[
\|f\|_{\BT^p}=|f(0)|+\left(\int_{\s_n}\left(\esssup_{z\in\Gamma(\xi)}(1-|z|^2)|Rf(z)|\right)^pd\sigma(\xi)\right)^{1/p}.
\]
is a norm on $\BT^p$. This radial derivative description is equivalent to \cite[Definition 3]{Perala}; see \cite[Section 8.1]{Perala}. Recall also that the classical Bloch space $\mathcal{B}$ consists of holomorphic functions $f$ on $\B_n$ with
$$\|f\|_{\mathcal{B}}=|f(0)|+\sup_{z\in\B_n}(1-|z|^2)|Rf(z)|<\infty.$$
All four symbol spaces in Proposition~\ref{duality} are contained in $A_{n+\alpha}^1$. For $\HT_{q',\alpha}^{p'}$, this follows from \eqref{area_method} and H\"older's inequality; for $\CT_{q',\alpha}$, use $Q(0)=\B_n$ in its norm. For $\BT^{p'}$ and $\mathcal B$, radial integration shows that the integral means of order one grow at most logarithmically, which gives the same inclusion since $n+\alpha>-1$.

The duality identifications below follow from \cite[Theorems 9 and 24]{Perala}. For $p=1<q$, \cite[Theorem 24]{Perala} is stated for
$\alpha>-1$, but its proof, which uses \cite[Proposition 21]{Perala}, remains valid for $\alpha>-n-1$. The case $p=q=1$ also follows from $\HT_{1,\alpha}^1=A_{n+\alpha}^1$ and the Bergman--Bloch duality in \cite[Section 3.3]{Zhu}. When $q>1$, including $p=1$, the pairing is the absolutely convergent integral above; see \cite[Theorem C]{Perala}. When $q=1$, it is understood as the continuous extension from polynomials. In all cases, for $b$ in the corresponding dual space,
\begin{equation}\label{eq:dual-pairing-limit}
\langle f,b\rangle_{n+\alpha}=\lim_{r\to1^-}\int_{\B_n}f(z)\overline{b(rz)}
(1-|z|^2)^{n+\alpha}dV(z).
\end{equation}
For $p,q\geq1$, \eqref{area_method} and H\"older's inequality give $\HT_{q,\alpha}^p\subset A_{n+\alpha}^1$, so each regularized integral is finite. The identity
\[
\int_{\B_n}f(z)\overline{b(rz)}\,dV_{n+\alpha}(z)
=\langle f_r,b\rangle_{n+\alpha}
\]
holds first for polynomials and then by density, which together with \eqref{eq:dilation-convergence} gives \eqref{eq:dual-pairing-limit}.

\begin{proposition}\label{duality}
Let $1\leq p,q<\infty$ and $\alpha>-n-1$. Under the pairing $\langle\cdot,\cdot\rangle_{n+\alpha}$, the dual of $\HT_{q,\alpha}^p$ can be identified as follows with equivalent norms:
\begin{equation*}
(\HT_{q,\alpha}^p)^*=
\begin{cases}
\HT_{q',\alpha}^{p'},&1<p,q<\infty,\\
\CT_{q',\alpha},&p=1<q<\infty,\\
\BT^{p'},&q=1<p<\infty,\\
\mathcal B,&p=q=1.
\end{cases}
\end{equation*}
\end{proposition}

The operator formulation requires the following version of duality with different weights.

\begin{lemma}\label{lem:weighted-duality}
Let $1<p,q<\infty$, $\alpha,\beta>-n-1$, and
\[
\gamma=\frac{\alpha}{q}+\frac{\beta}{q'}.
\]
Under the pairing $\langle\cdot,\cdot\rangle_{n+\gamma}$,
\[
(\HT_{q,\alpha}^{p})^*=\HT_{q',\beta}^{p'}
\]
with equivalent norms. The pairing integral is absolutely convergent.
\end{lemma}

\begin{proof}
Equation~\eqref{area_method} and H\"older's inequality give
\[
\int_{\B_n}|f(z)g(z)|\,dV_{n+\gamma}(z)
\lesssim\|f\|_{\HT_{q,\alpha}^{p}}
\|g\|_{\HT_{q',\beta}^{p'}}.
\]
Conversely, Proposition~\ref{duality} represents each bounded linear functional $\Lambda$ on $\HT_{q,\alpha}^{p}$ by some $u\in\HT_{q',\alpha}^{p'}$ under $\langle\cdot,\cdot\rangle_{n+\alpha}$. Consider the fractional differential operator $R^{s,t}$ (see \cite[Section 2.2]{Perala} or \cite[p. 18]{Zhu}) and put
\[
v=\frac{V_{n+\alpha}(\B_n)}{V_{n+\gamma}(\B_n)}
R^{n+\alpha,\gamma-\alpha}u.
\]
Since $\gamma>-n-1$ and $\alpha+q'(\gamma-\alpha)=\beta>-n-1$, \cite[Theorem 2]{Perala} gives
\[
\|v\|_{\HT_{q',\beta}^{p'}}
\asymp\|u\|_{\HT_{q',\alpha}^{p'}}
\asymp\|\Lambda\|.
\]
Equation~\eqref{eq:monomial-pairing} and the definition of $R^{n+\alpha,\gamma-\alpha}$ yield
\[
\langle P,v\rangle_{n+\gamma}
=\langle P,u\rangle_{n+\alpha}=\Lambda(P)
\]
for every polynomial $P$. Polynomial density gives the representation on $\HT_{q,\alpha}^{p}$, and \eqref{eq:monomial-pairing} gives uniqueness.
\end{proof}

\subsection{Some integral estimates}

The following discrete version of Forelli--Rudin's estimate follows from \cite[Theorem 1.12]{Zhu} and the subharmonicity.

\begin{lemma}\label{lem:forelli-rudin}
Let $n<t<s$ and $Z=\{a_k\}$ be an $r$-lattice. Then for any $z\in\B_n$,
$$\sum_{k=1}^{\infty}\frac{(1-|a_k|^2)^t}{|1-\langle a_k,z\rangle|^s}\lesssim(1-|z|^2)^{t-s}.$$
\end{lemma}

The following Forelli--Rudin type estimate was established in \cite[Lemma 2.5]{OF}.

\begin{lemma}\label{FRgeneral}
Let $s>-1$, $r,t>0$ and $r+t>s+n+1>r,t$. Then for $z,u\in\overline{\B_n}$, one has
$$\int_{\B_n}\frac{(1-|w|^2)^sdV(w)}{|1-\langle u,w\rangle|^r|1-\langle z,w\rangle|^t}
\lesssim\frac{1}{|1-\langle z,u\rangle|^{r+t-s-n-1}}.$$
\end{lemma}

The next consequence is valid throughout the range $\alpha>-n-1$.

\begin{lemma}\label{lem:cone-integral}
Let $\alpha>-n-1$ and $\theta>n+1+\alpha$. Then, for $a\in\B_n$ and $\xi\in\s_n$,
\[
\int_{\Gamma(\xi)}
\frac{(1-|z|^2)^\alpha}{|1-\langle z,a\rangle|^\theta}\,dV(z)
\lesssim
\frac{1}{|1-\langle a,\xi\rangle|^{\theta-n-1-\alpha}}.
\]
\end{lemma}
\begin{proof}
Choose $\kappa>\max\{n,\theta\}$. Then
\[
\kappa+\alpha>-1,\qquad
\max\{\kappa,\theta\}<\kappa+n+1+\alpha<\kappa+\theta.
\]
Since $|1-\langle z,\xi\rangle|\asymp1-|z|^2$ on $\Gamma(\xi)$, Lemma~\ref{FRgeneral} gives
\begin{align*}
\int_{\Gamma(\xi)}
\frac{(1-|z|^2)^\alpha}{|1-\langle z,a\rangle|^\theta}\,dV(z)
&\lesssim
\int_{\B_n}\frac{(1-|z|^2)^{\kappa+\alpha}}
{|1-\langle z,\xi\rangle|^\kappa
 |1-\langle z,a\rangle|^\theta}\,dV(z)\\
&\lesssim
\frac{1}{|1-\langle a,\xi\rangle|^{\theta-n-1-\alpha}}.\qedhere
\end{align*}
\end{proof}

We also use the following kernel estimate from \cite[Lemma 4]{Ar} and \cite[Lemma 3.2]{Je}.

\begin{lemma}\label{lem:tent-kernel-comparison}
Let $0<s<\infty$ and $\lambda>n\max\{1,1/s\}$. If $\mu$ is a positive Borel measure on $\B_n$, then
\[
\int_{\s_n}
\left(
\int_{\B_n}
\left(\frac{1-|z|}{|1-\langle z,\xi\rangle|}\right)^{\lambda}d\mu(z)
\right)^{s}d\sigma(\xi)
\lesssim
\int_{\s_n}\mu(\Gamma(\xi))^{s}d\sigma(\xi).
\]
\end{lemma}

\section{Atomic decomposition}\label{sec:atomic}

The holomorphic synthesis assertion below is established in \cite[Lemma 14]{Perala}. We also need the estimate with absolute values to control the reconstruction error.

\begin{proposition}\label{synthesis}
Let $0<p,q<\infty$, $\alpha>-n-1$, and let $Z=\{a_k\}$ be an $r$-lattice. Suppose that
\[
\theta>n\max\left\{1,\frac1p,\frac1q,\frac qp\right\}
+\frac{n+1+\alpha}{q}.
\]
Then, for every $c=\{c_k\}\in T_q^p(Z)$,
\begin{equation}\label{eq:positive-synthesis}
\left\|\sum_{k=1}^{\infty}|c_k|
\frac{(1-|a_k|^2)^{\theta-(n+1+\alpha)/q}}
{|1-\langle\cdot,a_k\rangle|^\theta}
\right\|_{T_{q,\alpha}^p}
\lesssim\|c\|_{T_q^p(Z)}.
\end{equation}
In particular,
\[
f(z)=\sum_{k=1}^{\infty}c_k
\frac{(1-|a_k|^2)^{\theta-(n+1+\alpha)/q}}
{(1-\langle z,a_k\rangle)^\theta}
\]
belongs to $\HT_{q,\alpha}^p$ with
$\|f\|_{\HT_{q,\alpha}^p}\lesssim\|c\|_{T_q^p(Z)}$.
The series converges in the tent quasi-norm and uniformly on compact subsets of $\B_n$.
The constants may depend on $r$.
\end{proposition}
\begin{proof}
First suppose that $c$ has finite support, and write
\[
F(z)=\sum_k|c_k|
\frac{(1-|a_k|^2)^{\theta-(n+1+\alpha)/q}}
{|1-\langle z,a_k\rangle|^\theta}.
\]
For $0<q\leq1$,
\[
F(z)^q\leq\sum_k|c_k|^q
\frac{(1-|a_k|^2)^{q\theta-n-1-\alpha}}
{|1-\langle z,a_k\rangle|^{q\theta}}.
\]
Since $q\theta-n-1-\alpha>n\max\{1,q/p\}$, Lemmas~\ref{lem:cone-integral} and~\ref{lem:tent-kernel-comparison} give
$\|F\|_{T_{q,\alpha}^p}\lesssim\|c\|_{T_q^p(Z)}$.

If $q>1$, then $n<\theta-(n+1+\alpha)/q<\theta$.
H\"older's inequality and Lemma~\ref{lem:forelli-rudin} give
\[
F(z)^q\lesssim
(1-|z|^2)^{-(n+1+\alpha)/q'}
\sum_k|c_k|^q
\frac{(1-|a_k|^2)^{\theta-(n+1+\alpha)/q}}
{|1-\langle z,a_k\rangle|^\theta}.
\]
Since $\alpha-(n+1+\alpha)/q'>-n-1$, Lemma~\ref{lem:cone-integral} gives
\[
\int_{\Gamma(\xi)}F(z)^q\,dV_\alpha(z)
\lesssim\sum_k|c_k|^q
\left(\frac{1-|a_k|^2}{|1-\langle a_k,\xi\rangle|}\right)^{\theta-(n+1+\alpha)/q}.
\]
Now
\[
\theta-\frac{n+1+\alpha}{q}>n\max\{1,q/p\},
\]
so Lemma~\ref{lem:tent-kernel-comparison} gives
$\|F\|_{T_{q,\alpha}^p}\lesssim\|c\|_{T_q^p(Z)}$.

The monotone convergence theorem proves \eqref{eq:positive-synthesis} for arbitrary $c\in T_q^p(Z)$.
Applying this estimate to differences of holomorphic partial sums and using Lemma~\ref{lem:sequence-density} gives convergence in $\HT_{q,\alpha}^p$.
Equation~\eqref{eq:tent-pointwise} gives uniform convergence on compact subsets.
\end{proof}

The reconstruction for $q=1$ was proved in \cite[Lemma 16]{Perala}. We give the argument for arbitrary $0<p,q<\infty$ and $\alpha>-n-1$, using a fixed lattice for local estimates and a finer lattice for reconstruction, as in \cite[Section 2]{CR}.

\begin{theorem}\label{atomic}
Let $0< p,q<\infty$, $\alpha>-n-1$, and
$$\theta>n\max\left\{1,\frac{1}{p},\frac{1}{q},\frac{q}{p}\right\}+\frac{n+1+\alpha}{q}.$$
Then there exists an $r$-lattice $Z=\{a_k\}$ such that every $f\in \HT_{q,\alpha}^p$ has a representation
\begin{equation}\label{eq:atomic-reconstruction}
f(z)=\sum_{k=1}^\infty c_k
\frac{(1-|a_k|^2)^{\theta-(n+1+\alpha)/q}}{(1-\langle z,a_k\rangle)^{\theta}},\quad z\in\B_n,
\end{equation}
where $\{c_k\}\in T_q^p(Z)$ with 
$\|\{c_k\}\|_{T_q^p(Z)}\lesssim\|f\|_{\HT_{q,\alpha}^p}$, and the series converges in the quasi-norm of $\HT_{q,\alpha}^p$.
\end{theorem}
\begin{proof}
Fix a $\delta$-lattice $\{z_k\}$ with $0<\delta<1/8$. For $0<r<\delta/4$, choose an $r$-lattice $Z=\{a_j\}$ and a Borel partition $\{D_j\}$ of $\B_n$ such that
\[
D(a_j,r/4)\subset D_j\subset D(a_j,r);
\]
see \cite[Lemma 2.28]{Zhu}. Since $\theta>n$, define
\[
Tf(z)=\frac{\Gamma(\theta)}{n!\,\Gamma(\theta-n)}
\sum_{j=1}^{\infty}
\frac{V_{\theta-n-1}(D_j)f(a_j)}{(1-\langle z,a_j\rangle)^\theta}.
\]
The normalizing factor is the one in the reproducing formula for weighted Bergman spaces. Weighted volume estimates and subharmonicity give, for fixed $r$,
\begin{equation}\label{eq:sample-coefficient-bound}
\begin{aligned}
&V_{\theta-n-1}(D_j)|f(a_j)|
 (1-|a_j|^2)^{-\theta+(n+1+\alpha)/q}\\
&\qquad\lesssim
\left(\int_{D(a_j,r)}|f(w)|^q\,dV_\alpha(w)\right)^{1/q}.
\end{aligned}
\end{equation}
The bounded overlap of $D(a_j,r)$ and a change of aperture show that the sequence of these coefficients belong to $T_q^p(Z)$, with norm controlled by $\|f\|_{\HT_{q,\alpha}^p}$. Proposition~\ref{synthesis} therefore defines a bounded operator $T$ on $\HT_{q,\alpha}^p$.

We first estimate $I-T$ on polynomials. Assign each index $j$ to one index $k$ for which $a_j\in D(z_k,\delta)$. Since $r<\delta/4$, we have $D_j\subset D(z_k,5\delta/4)$. Cauchy's estimate on the larger ball $D(z_k,2\delta)$, after an automorphism sending $z_k$ to $0$, and subharmonicity give
\[
|f(w)-f(a_j)|
\lesssim r(1-|z_k|^2)^{-(n+1+\alpha)/q}
\left(\int_{D(z_k,2\delta)}|f|^q\,dV_\alpha\right)^{1/q},
\qquad w\in D_j,
\]
and
\[
|f(a_j)|
\lesssim (1-|z_k|^2)^{-(n+1+\alpha)/q}
\left(\int_{D(z_k,2\delta)}|f|^q\,dV_\alpha\right)^{1/q}.
\]
For the same $w$ and every $z\in\B_n$, the kernel estimates give
\[
\left|\frac{1}{(1-\langle z,w\rangle)^\theta}
-\frac{1}{(1-\langle z,a_j\rangle)^\theta}\right|
\lesssim\frac{r}{|1-\langle z,z_k\rangle|^\theta}.
\]
All constants here may depend on the fixed $\delta$, but are independent of $r,j,k$ and $f$. The sets $D_j$ assigned to $k$ are disjoint subsets of $D(z_k,2\delta)$, so their total $V_{\theta-n-1}$-measure is at most a constant times $(1-|z_k|^2)^\theta$. Subtracting the discrete sum from the normalized reproducing integral and grouping these sets yields
\begin{equation}\label{|f-Tf|}
|f(z)-Tf(z)|\leq
Cr\sum_{k=1}^{\infty}\frac{(1-|z_k|^2)^{\theta-(n+1+\alpha)/q}}{|1-\langle z,z_k\rangle|^{\theta}}
\left(\int_{D(z_k,2\delta)}|f|^qdV_{\alpha}\right)^{1/q},
\end{equation}
where $C$ is independent of $r$ and $f$.
Bounded overlap and change of aperture give
\[
\left\|\left\{
\left(\int_{D(z_k,2\delta)}|f|^q\,dV_\alpha\right)^{1/q}
\right\}\right\|_{T_q^p(\{z_k\})}
\lesssim\|f\|_{\HT_{q,\alpha}^p}.
\]
Applying \eqref{eq:positive-synthesis} on the fixed $\delta$-lattice to \eqref{|f-Tf|}, we obtain
\[
\|f-Tf\|_{\HT_{q,\alpha}^p}
\leq Cr\|f\|_{\HT_{q,\alpha}^p}.
\]
The constant is independent of $r$ because the lattice used in this estimate is fixed.
Since $T$ is bounded and polynomials are dense, the estimate holds for every $f\in\HT_{q,\alpha}^p$.
Choose $r$ so small that $\|I-T\|<1$.
The tent quasi-norm satisfies the triangle inequality after taking the power $\min\{1,p,q\}$; hence
\[
T^{-1}f=\sum_{m=0}^{\infty}(I-T)^m f
\]
converges in $\HT_{q,\alpha}^p$ and defines a bounded inverse.

For $g=T^{-1}f$, put
\[
c_j=\frac{\Gamma(\theta)}{n!\,\Gamma(\theta-n)}
V_{\theta-n-1}(D_j)g(a_j)
(1-|a_j|^2)^{-\theta+(n+1+\alpha)/q}.
\]
The identity $f=Tg$ gives \eqref{eq:atomic-reconstruction}.
By \eqref{eq:sample-coefficient-bound}, bounded overlap and change of aperture,
\[
\|\{c_j\}\|_{T_q^p(Z)}\lesssim\|g\|_{\HT_{q,\alpha}^p}
\lesssim\|f\|_{\HT_{q,\alpha}^p}.
\]
Proposition~\ref{synthesis} gives convergence in the tent quasi-norm.
\end{proof}

\section{Proofs of main results}\label{sec:proof}

We first establish a product estimate and a weak product inclusion for arbitrary positive exponents.

\begin{lemma}\label{lem:product-estimate}
Let $0<p,p_1,p_2,q,q_1,q_2<\infty$ and $\alpha,\alpha_1,\alpha_2>-n-1$. Suppose that the condition \eqref{eq:intro-balance} holds. Then for any $f\in\HT_{q_1,\alpha_1}^{p_1}$ and $g\in\HT_{q_2,\alpha_2}^{p_2}$, $fg\in\HT_{q,\alpha}^p$, and
$$\|fg\|_{\HT_{q,\alpha}^p}
\lesssim
\|f\|_{\HT_{q_1,\alpha_1}^{p_1}}
\|g\|_{\HT_{q_2,\alpha_2}^{p_2}}.$$
Consequently, if $p,q\geq1$, then $\HT_{q_1,\alpha_1}^{p_1}\odot\HT_{q_2,\alpha_2}^{p_2}\subset\HT_{q,\alpha}^p$ continuously.
\end{lemma}
\begin{proof}
Apply H\"older's inequality on each $\Gamma(\xi)$ with exponents $q_1/q$ and $q_2/q$, and then on $\s_n$ with exponents $p_1/p$ and $p_2/p$. If $p,q\geq1$, Minkowski's inequality gives the estimate for every summable product representation. Taking the infimum proves the continuous inclusion.
\end{proof}

\begin{proposition}\label{prop:weak-product-inclusion}
Let $0<p,p_1,p_2,q,q_1,q_2<\infty$ and $\alpha,\alpha_1,\alpha_2>-n-1$ satisfy \eqref{eq:intro-balance}. Then
\[
\HT_{q,\alpha}^p
\subset\HT_{q_1,\alpha_1}^{p_1}\odot\HT_{q_2,\alpha_2}^{p_2},
\qquad
\|f\|_{\HT_{q_1,\alpha_1}^{p_1}\odot\HT_{q_2,\alpha_2}^{p_2}}
\lesssim\|f\|_{\HT_{q,\alpha}^p}.
\]
\end{proposition}
\begin{proof}
Choose $\theta_1,\theta_2$ satisfying the hypotheses of Proposition~\ref{synthesis} for $(p_1,q_1,\alpha_1)$ and $(p_2,q_2,\alpha_2)$, respectively, and large enough that $\theta:=\theta_1+\theta_2$ satisfies the hypothesis of Theorem~\ref{atomic}.
For $f\in\HT_{q,\alpha}^p$, that theorem gives an $r$-lattice $Z=\{a_k\}$ and $\lambda=\{\lambda_k\}\in T_q^p(Z)$ such that
\[
f(z)=\sum_{k=1}^{\infty}\lambda_k
\frac{(1-|a_k|^2)^{\theta-(n+1+\alpha)/q}}
{(1-\langle z,a_k\rangle)^\theta},
\qquad
\|\lambda\|_{T_q^p(Z)}\lesssim\|f\|_{\HT_{q,\alpha}^p}.
\]
Let $f_N$ be the sum over $1\leq k\leq N$. Then
\[
\lim_{N\to\infty}\|f_N-f\|_{\HT_{q,\alpha}^p}=0.
\]

For each $N$, Proposition~\ref{factor} gives a factorization
$\lambda^{(N)}=\{c_kd_k\}$ with $c,d$ supported on $\{1,\ldots,N\}$ and
\[
\|c\|_{T_{q_1}^{p_1}(Z)}
\|d\|_{T_{q_2}^{p_2}(Z)}
\lesssim\|\lambda^{(N)}\|_{T_q^p(Z)}.
\]
For $\varepsilon\in\{-1,1\}^N$, put
\[
g_\varepsilon(z)=\sum_{k=1}^N\varepsilon_kc_k
\frac{(1-|a_k|^2)^{\theta_1-(n+1+\alpha_1)/q_1}}
{(1-\langle z,a_k\rangle)^{\theta_1}},
\qquad z\in\B_n,
\]
and
\[
h_\varepsilon(z)=\sum_{k=1}^N\varepsilon_kd_k
\frac{(1-|a_k|^2)^{\theta_2-(n+1+\alpha_2)/q_2}}
{(1-\langle z,a_k\rangle)^{\theta_2}},
\qquad z\in\B_n.
\]
Proposition~\ref{synthesis} yields
\[
\|g_\varepsilon\|_{\HT_{q_1,\alpha_1}^{p_1}}
\lesssim\|c\|_{T_{q_1}^{p_1}(Z)},
\qquad
\|h_\varepsilon\|_{\HT_{q_2,\alpha_2}^{p_2}}
\lesssim\|d\|_{T_{q_2}^{p_2}(Z)},
\]
uniformly in $N$ and $\varepsilon$. Since
\[
\frac{n+1+\alpha}{q}
=\frac{n+1+\alpha_1}{q_1}
+\frac{n+1+\alpha_2}{q_2}
\]
and
\[
2^{-N}\sum_{\varepsilon\in\{-1,1\}^N}\varepsilon_j\varepsilon_k
=\delta_{jk},
\]
we have
\[
f_N=2^{-N}\sum_{\varepsilon\in\{-1,1\}^N}g_\varepsilon h_\varepsilon.
\]
Consequently,
\begin{equation}\label{f_N-norm}
\begin{aligned}
\|f_N\|_{\HT_{q_1,\alpha_1}^{p_1}\odot\HT_{q_2,\alpha_2}^{p_2}}
&\leq 2^{-N}\sum_{\varepsilon\in\{-1,1\}^N}
\|g_\varepsilon\|_{\HT_{q_1,\alpha_1}^{p_1}}
\|h_\varepsilon\|_{\HT_{q_2,\alpha_2}^{p_2}}\\
&\lesssim\|\lambda^{(N)}\|_{T_q^p(Z)}
\leq\|\lambda\|_{T_q^p(Z)}.
\end{aligned}
\end{equation}
This estimate applies to every finitely supported coefficient sequence. Hence, for $M>N$,
\[
\|f_M-f_N\|_{\HT_{q_1,\alpha_1}^{p_1}\odot\HT_{q_2,\alpha_2}^{p_2}}
\lesssim\|\lambda^{(M)}-\lambda^{(N)}\|_{T_q^p(Z)}
\leq\|\lambda-\lambda^{(N)}\|_{T_q^p(Z)}.
\]
By Lemma~\ref{lem:sequence-density} and completeness, $f_N$ converges in the weak product. The point evaluation bounds, including \eqref{eq:tent-pointwise}, identify its limit with $f$. Taking limits in \eqref{f_N-norm} gives
\[
\|f\|_{\HT_{q_1,\alpha_1}^{p_1}\odot\HT_{q_2,\alpha_2}^{p_2}}
\lesssim\|\lambda\|_{T_q^p(Z)}
\lesssim\|f\|_{\HT_{q,\alpha}^p}.\qedhere
\]
\end{proof}

\begin{proof}[Proof of Theorem~\ref{thm:intro-canonical}]
Proposition~\ref{prop:weak-product-inclusion} gives one continuous inclusion. Since $p,q\geq1$, Lemma~\ref{lem:product-estimate} gives the reverse inclusion and its norm estimate.
\end{proof}


\begin{proof}[Proof of Theorem \ref{thm:intro-hankel}]
For the fixed symbol $b\in A_{n+\alpha}^1$, define the linear functional
$\Lambda_b(P)=\langle P,b\rangle_{n+\alpha}$ on holomorphic polynomials. Then
\[
H_b(P,Q)=\Lambda_b(PQ).
\]
Assume first that $b$ belongs to the symbol space specified in the theorem. By Proposition~\ref{duality}, $\Lambda_b$ extends to a bounded linear functional on $\HT_{q,\alpha}^p$ whose norm is comparable to the norm of $b$ in the corresponding symbol space. Lemma~\ref{lem:product-estimate} therefore gives for any polynomials $P,Q$,
\[
|H_b(P,Q)|=|\Lambda_b(PQ)|
\lesssim
\|\Lambda_b\|_{(\HT_{q,\alpha}^p)^*}
\|P\|_{\HT_{q_1,\alpha_1}^{p_1}}
\|Q\|_{\HT_{q_2,\alpha_2}^{p_2}}.
\]
Thus $\|H_b\|\lesssim\|\Lambda_b\|_{(\HT_{q,\alpha}^p)^*}$.
For $g\in\HT_{q_1,\alpha_1}^{p_1}$ and $h\in\HT_{q_2,\alpha_2}^{p_2}$, polynomial density and Lemma~\ref{lem:product-estimate} show that the extension satisfies
\[
H_b(g,h)=\Lambda_b(gh).
\]

Conversely, suppose that $H_b$ is bounded. Let $P$ be a polynomial and consider any representation
\[
P=\sum_{k=1}^{\infty}g_kh_k,
\qquad
\sum_{k=1}^{\infty}\|g_k\|_{\HT_{q_1,\alpha_1}^{p_1}}
\|h_k\|_{\HT_{q_2,\alpha_2}^{p_2}}<\infty.
\]
Since $b\in A_{n+\alpha}^1$, for $0<r<1$ we have
\[
\begin{aligned}
\langle P_r,b\rangle_{n+\alpha}
&=\int_{\B_n}P(rz)\overline{b(z)}\,dV_{n+\alpha}(z)\\
&=\sum_{k=1}^{\infty}\int_{\B_n}
 g_k(rz)h_k(rz)\overline{b(z)}\,dV_{n+\alpha}(z)\\
&=\sum_{k=1}^{\infty}H_b(g_{k,r},h_{k,r}).
\end{aligned}
\]
The interchange of the series and integral follows from absolute uniform convergence on $\{w:|w|\leq r\}$ and integrability of $b$. Each dilate admits uniform polynomial approximation on $\overline{\B_n}$, which also gives convergence in the factor norms and proves the last equality. By \eqref{eq:dilation-convergence},
\[
|\langle P_r,b\rangle_{n+\alpha}|
\lesssim\|H_b\|
\sum_{k=1}^{\infty}\|g_k\|_{\HT_{q_1,\alpha_1}^{p_1}}
\|h_k\|_{\HT_{q_2,\alpha_2}^{p_2}},
\]
with a constant independent of $r$. Letting $r$ tend to $1$, taking the infimum over all such representations and applying Theorem~\ref{thm:intro-canonical}, we obtain
\[
|\langle P,b\rangle_{n+\alpha}|
\lesssim\|H_b\|\,
\|P\|_{\HT_{q_1,\alpha_1}^{p_1}\odot\HT_{q_2,\alpha_2}^{p_2}}
\lesssim\|H_b\|\,\|P\|_{\HT_{q,\alpha}^p}.
\]
Thus $\Lambda_b$ extends by polynomial density to a bounded linear functional on $\HT_{q,\alpha}^p$. Proposition~\ref{duality} gives a representing function in the stated symbol space, with norm controlled by $\|H_b\|$. Equation~\eqref{eq:monomial-pairing} shows that this function equals $b$.
\end{proof}

\begin{proof}[Proof of Proposition~\ref{prop:hankel-form-operator}]
By \eqref{eq:hankel-range-weight} and Lemma~\ref{lem:weighted-duality}, the dual of $\HT_{q_2,\alpha_2}^{p_2}$ can be identified with $\HT_{q_2',\beta}^{p_2'}$ under the pairing $\langle\cdot,\cdot\rangle_{n+\alpha}$.

Suppose first that $H_b$ is bounded. For each polynomial $f$, the functional $g\mapsto H_b(f,g)$ has a unique representing function $u_f\in\HT_{q_2',\beta}^{p_2'}$, with
\[
\langle g,u_f\rangle_{n+\alpha}=H_b(f,g),
\qquad
\|u_f\|_{\HT_{q_2',\beta}^{p_2'}}
\lesssim\|H_b\|\,\|f\|_{\HT_{q_1,\alpha_1}^{p_1}}.
\]
Since $1\in\HT_{q_2,\alpha_2}^{p_2}$, the above equality gives $u_f\in A_{n+\alpha}^1$. Equation~\eqref{eq:monomial-pairing} and the kernel expansion in \eqref{eq:weighted-bergman-projection} therefore identify the Taylor coefficients and give
\[
u_f=P_{n+\alpha}(b\overline f)
=\overline{h_{\overline b}^{\,n+\alpha}f}.
\]
Hence $\|h_{\overline b}^{\,n+\alpha}\|\lesssim\|H_b\|$, and polynomial density gives the bounded extension.

Conversely, suppose that the stated operator is bounded. The same coefficient identity gives, for polynomials $f,g$,
\[
\begin{aligned}
|H_b(f,g)|
&=\bigl|\langle g,\overline{h_{\overline b}^{\,n+\alpha}f}\rangle_{n+\alpha}\bigr|\\
&\lesssim\|g\|_{\HT_{q_2,\alpha_2}^{p_2}}
\|h_{\overline b}^{\,n+\alpha}f\|_{\overline{\HT_{q_2',\beta}^{p_2'}}}\\
&\leq\|h_{\overline b}^{\,n+\alpha}\|
\|f\|_{\HT_{q_1,\alpha_1}^{p_1}}
\|g\|_{\HT_{q_2,\alpha_2}^{p_2}}.
\end{aligned}
\]
This proves the reverse norm estimate. Lemma~\ref{lem:weighted-duality} gives absolute convergence of the integral in \eqref{eq:hankel-operator-pairing}, and polynomial density gives that identity for all $f\in\HT_{q_1,\alpha_1}^{p_1}$ and $g\in\HT_{q_2,\alpha_2}^{p_2}$.

Under the hypotheses of Theorem~\ref{thm:intro-hankel}, apply Lemma~\ref{lem:weighted-duality} with the indices interchanged to $f\mapsto H_b(f,1)$. By \eqref{eq:monomial-pairing}, its representing function is $b$, so
\[
\int_{\B_n}|bf|\,dV_{n+\alpha}
\lesssim\|H_b\|\,\|f\|_{\HT_{q_1,\alpha_1}^{p_1}}.
\]
Polynomial approximation and local kernel bounds give \eqref{eq:small-hankel-definition} on the whole domain.
\end{proof}

\end{document}